\documentclass[11pt,a4paper]{amsart}
\usepackage[T1]{fontenc}
\usepackage[utf8]{inputenc}
\usepackage{lmodern}
\usepackage{amsmath,amssymb,amsthm,mathtools}
\usepackage[margin=1.2in]{geometry}
\usepackage[colorlinks=true,linkcolor=blue,citecolor=blue,urlcolor=blue]{hyperref}
\hypersetup{pdftitle={Counterexamples to the generalized Terao conjecture for 21 lines},pdfauthor={Cristian Anghel, Cristina Anghel, Rares Stan}}

\numberwithin{equation}{section}
\newtheorem{theorem}{Theorem}[section]
\newtheorem{lemma}[theorem]{Lemma}
\newtheorem{proposition}[theorem]{Proposition}
\newtheorem{corollary}[theorem]{Corollary}
\theoremstyle{definition}

\newtheorem{question}[theorem]{Question}
\theoremstyle{remark}
\newtheorem{remark}[theorem]{Remark}

\newcommand{\A}{\mathcal{A}}
\newcommand{\B}{\mathcal{B}}
\newcommand{\PP}{\mathbb{P}}
\newcommand{\C}{\mathbb{C}}
\newcommand{\Q}{\mathbb{Q}}
\newcommand{\R}{\mathbb{R}}
\newcommand{\Z}{\mathbb{Z}}
\newcommand{\cO}{\mathcal{O}}
\newcommand{\TA}[1]{\mathcal{T}\langle #1\rangle}
\newcommand{\mdr}{\operatorname{mdr}}

\title[Counterexamples to the generalized Terao conjecture]{Counterexamples to the generalized Terao conjecture for $21$ lines}

\author{Cristian Anghel}
\address{Simion Stoilow Institute of Mathematics of the Romanian Academy, P.O. Box 1-764, RO-014700 Bucharest, Romania}
\email{cristian.anghel@imar.ro}

\author{Cristina Anghel}
\address{Laboratoire de math\'ematiques Blaise Pascal, Universit\'e Clermont-Auvergne, Campus des C\'ezeaux 3, place Vasarely, 63178 Aubi\`ere, France; Institute of Mathematics ``Simion Stoilow'' of the Romanian Academy, 21 Calea Grivi\textcommabelow{t}ei Street, 010702 Bucharest, Romania}
\email{cristina.anghel@uca.fr; cranghel@imar.ro}

\author{Rare\textcommabelow{s} Stan}
\address{Simion Stoilow Institute of Mathematics of the Romanian Academy, P.O. Box 1-764, RO-014700 Bucharest, Romania}
\email{rstan@imar.ro}
\date{December 7, 2026}


\begin{document}

\begin{abstract}
Cook, Harbourne, Migliore and Nagel asked whether the generic splitting type of the bundle of logarithmic vector fields of an arrangement of lines in the complex projective plane is determined by the intersection lattice of the arrangement.
Abe, Dimca and Sticlaru conjectured that it is, and Dimca and Pokora stated this conjecture in an equivalent form in terms of the Jacobian module, the generalized Terao conjecture.
This conjecture implies Terao's conjecture for line arrangements, and it holds for arrangements of at most $18$ lines; the cases of $14$, $15$, $16$, $17$ and $18$ lines, and a part of the case of $13$ lines, are due to the first and third authors.
We disprove it by giving two arrangements of $21$ lines which have isomorphic intersection lattices and whose bundles have the generic splitting types $(9,11)$ and $(10,10)$; the first bundle is not semistable and the second one is stable.
The first arrangement consists of $21$ of the $27$ lines of the monomial arrangement $\A(8,1,3)$, and the second one is a deformation of it.
The two arrangements belong to an infinite family, which is obtained from arrangements of $4n+4$ lines through the vertices of a triangle by the covers $(x:y:z)\mapsto(x^k:y^k:z^k)$ of the plane.
Adding general lines to the arrangements of this family, or deleting lines, we obtain such pairs for every number of lines $d\ge53$ and for $d\in\{21,29,30,31,37,\dots,43,45,\dots,51\}$.
In each pair the two arrangements are joined by a family of arrangements with constant intersection lattice, so by a theorem of Randell the generic splitting type is not determined by the topology of the complement, or of the embedding of the arrangement in the plane, either.
The arrangements in these pairs are not free, and the covers preserve freeness; so the examples are not counterexamples to Terao's conjecture.
\end{abstract}

\maketitle

\setcounter{tocdepth}{1}
\tableofcontents

\section{Introduction}

Let $\A$ be an arrangement of $d$ lines in $\PP^2=\PP^2_\C$, with defining polynomial $Q=\prod_{H\in\A}\alpha_H\in S=\C[x,y,z]$.
The module of logarithmic derivations of $\A$ is $D(\A)=\{\theta\in\operatorname{Der}_\C(S):\theta(\alpha_H)\in\alpha_HS\text{ for all }H\in\A\}$, graded by the degree of the coefficients; it is the direct sum of $S\theta_E$, where $\theta_E=x\partial_x+y\partial_y+z\partial_z$, and of $D_0(\A)=\{\theta\in D(\A):\theta(Q)=0\}$, the module of Jacobian syzygies of $Q$.
We write
\[
\mdr(\A)=\min\{r:\ D_0(\A)_r\neq0\}.
\]
Let $\TA{\A}$ be the sheaf on $\PP^2$ associated with $D_0(\A)$.
It is a vector bundle of rank $2$ with $c_1=1-d$ and $H^0(\TA{\A}(r))=D_0(\A)_r$, a twist of the bundle of vector fields tangent to $\A$.
For a general line $\ell$ one has $\TA{\A}|_\ell\cong\cO_\ell(-\kappa)\oplus\cO_\ell(\kappa+1-d)$ with $\kappa=\kappa(\A)\le(d-1)/2$, and the pair $(\kappa,d-1-\kappa)$ is the \emph{generic splitting type} of $\A$.
In \cite{AS2,AS3} this number is denoted by $k$; in this paper the letter $k$ is the degree of a cover of the plane.
By \cite[Proposition~3.2]{AD}, see also \cite[Proposition~2.1]{AS2},
\begin{equation}\label{eq:k}
\kappa(\A)=\min\bigl\{\mdr(\A),\ \lfloor (d-1)/2\rfloor\bigr\}.
\end{equation}
Indeed, if $\mdr(\A)\ge(d-1)/2$ the bundle $\TA{\A}$ is semistable and its generic splitting type is balanced by the theorem of Grauert and M\"ulich, and otherwise a derivation of minimal degree gives the maximal destabilizing subsheaf.
The arrangement is \emph{free} if $D_0(\A)$ is a free module, that is, if $\TA{\A}$ is a sum of two line bundles.

Terao's conjecture states that freeness is determined by the intersection lattice $L(\A)$, see \cite{OT}.
The minimal degree $\mdr(\A)$ is not determined by $L(\A)$: Ziegler's two arrangements of nine lines have the same lattice and minimal degrees $5$ and $6$ \cite{Zi}, see \cite[Remark~3.9]{ADS}, and Dimca and Pokora gave two arrangements of nine lines with the same lattice and minimal degrees $4$ and $5$ \cite{DP9}; see also \cite{DPZ}.
In both pairs the two arrangements have the generic splitting type $(4,4)$.
Cook, Harbourne, Migliore and Nagel asked whether the generic splitting type is determined by the lattice \cite[Question~7.12]{CHMN}; a positive answer would imply Terao's conjecture \cite[Corollary~7.11]{CHMN}.
The positive answer, that is, the statement
\[
L(\A)\cong L(\B)\ \Longrightarrow\ \kappa(\A)=\kappa(\B),
\]
was conjectured by Abe, Dimca and Sticlaru \cite[Conjecture~1.5]{ADS} and by Dimca \cite[Conjecture~3.9]{Di}; it is called (GST) in \cite[Conjecture~1.1]{AS2}.
Equivalent conjectures, in terms of the Jacobian module of $Q$ and of the minimal degree, are \cite[Conjecture~3.7]{Di}, \cite[Conjecture~1.1]{DP} and \cite[Conjecture~1.2]{DP9}; the last one states that $\mdr(\A)$ is determined by $L(\A)$ if $\mdr(\A)<(d-2)/2$.
The conjecture of \cite{DP} is the generalized Terao conjecture of the title: it states that the invariant $\nu(\A)$ of the Jacobian module, which is recalled in Remark~(3) below, is determined by $L(\A)$, and it implies Terao's conjecture because $\A$ is free if and only if $\nu(\A)=0$.
These equivalent statements were proved for $d\le12$, and for $d=13$ if the maximal multiplicity of a point is not $5$, in \cite[Theorem~1.3]{DP}, for $d\le16$ in \cite[Theorem~B]{AS2} and for $d\le18$ in \cite[Theorem~1.1]{AS3}.
The purpose of this paper is to show that they fail for $d=21$.

\begin{theorem}\label{thm:21}
For $\tau\in\C\setminus\{0,1\}$ let $\A_\tau$ be the arrangement of $21$ lines in $\PP^2_\C$ defined by
\[
Q_\tau=xyz\,(x^2-\tau y^2)(x^4-\tau y^4)\,(y^2-z^2)(z^4-\tau y^4)\,(x^2-z^2)(x^4-\tau z^4).
\]
\begin{enumerate}
\item[\textup{(a)}] The intersection lattices of the arrangements $\A_\tau$, $\tau\in\C\setminus\{0,1\}$, are isomorphic.
They have three points of multiplicity $8$, twenty-four triple points and fifty-four double points.
\item[\textup{(b)}] For $\tau=-1$ one has $\mdr(\A_{-1})=9$.
The generic splitting type of $\A_{-1}$ is $(9,11)$, the bundle $\TA{\A_{-1}}$ is not semistable, and $D_0(\A_{-1})$ has three generators, of degrees $9$, $13$, $13$, and one relation, of degree $15$.
\item[\textup{(c)}] For $\tau\neq-1$ one has $\mdr(\A_\tau)=11$.
The generic splitting type of $\A_\tau$ is $(10,10)$, the bundle $\TA{\A_\tau}$ is stable, and $D_0(\A_\tau)$ has three generators of degree $11$ and one relation of degree $13$.
\end{enumerate}
\end{theorem}

Since $(x^2+y^2)(x^4+y^4)=(x^8-y^8)/(x^2-y^2)$, the arrangement $\A_{-1}$ is obtained from the monomial arrangement $\A(8,1,3)$, defined by $xyz(x^8-y^8)(y^8-z^8)(z^8-x^8)$, by deleting the six lines $x=\pm y$, $z=\pm iy$ and $x=\pm iz$.
A derivation of degree $9$ of $\A_{-1}$ is $x^9\partial_x+y^9\partial_y+z^9\partial_z$, which is tangent to all the lines of $\A(8,1,3)$.
So the content of Theorem~\ref{thm:21} is that this sub-arrangement of $\A(8,1,3)$ can be deformed, with its lattice, to arrangements without a Jacobian syzygy of degree less than $11$.

Theorem~\ref{thm:21} is the first case of the following statement.
For $k\ge1$ let $\sigma_k\colon\PP^2\to\PP^2$ be the morphism $(x:y:z)\mapsto(x^k:y^k:z^k)$.

\begin{theorem}\label{thm:family}
For all integers $n\ge2$ and $k\ge2$ there are two arrangements $\A_0$, $\A_1$ of $d=k(4n+1)+3$ lines in $\PP^2_\C$ with $L(\A_0)\cong L(\A_1)$ and
\[
\mdr(\A_0)=2kn+1<\lfloor (d-1)/2\rfloor,\qquad\mdr(\A_1)=2kn+k+1>(d-1)/2 .
\]
The generic splitting type of $\A_0$ is $(2kn+1,\,2kn+k+1)$ and that of $\A_1$ is $\bigl(2kn+1+\lfloor k/2\rfloor,\,2kn+1+\lceil k/2\rceil\bigr)$; the bundle $\TA{\A_1}$ is stable and $\TA{\A_0}$ is not semistable.
Both arrangements are preimages under $\sigma_k$ of arrangements of $4n+4$ lines, and neither is free.
\end{theorem}

The arrangements of $4n+4$ lines in question, which we denote by $\B_n(g)$, have the same lattice for all values of the parameter $g$ which we consider, and $\mdr(\B_n(g))$ is $2n+1$ or $2n+2$; these two numbers are $\lfloor (d'-1)/2\rfloor$ and $\lfloor (d'-1)/2\rfloor+1$ for $d'=4n+4$, so the generic splitting type of $\B_n(g)$ does not depend on $g$, as it must for $d'\le18$.
The base change by $\sigma_k$ replaces $\mdr-1$ by $k(\mdr-1)$ and $d'-3$ by $k(d'-3)$ (Proposition~\ref{prop:pullback}), and this moves the two minimal degrees to different sides of $(d-1)/2$.
The values of $d$ in Theorem~\ref{thm:family} are $21,29,30,37,39,42,\dots$
More values are obtained by adding general lines, or by deleting lines.

\begin{theorem}\label{thm:range}
Let $n\ge2$ and $k\ge2$ be integers, and let $d$ be an integer with
\[
4kn+5\ \le\ d\ \le\ 4kn+2k+1 .
\]
Then there are two arrangements of $d$ lines in $\PP^2_\C$ with isomorphic intersection lattices and different generic splitting types.
In particular there are such arrangements for every $d\ge53$, and for
\[
d\in\{21,\ 29,\,30,\,31,\ 37,\,38,\dots,43,\ 45,\,46,\dots,51\}.
\]
\end{theorem}

In all these pairs the two arrangements are members of a family of arrangements, parametrized by a connected space, along which the intersection lattice is constant.
By a theorem of Randell \cite{Ra}, two arrangements which are joined by a smooth family with constant intersection lattice have diffeomorphic complements, and the pairs formed by $\PP^2$ and the union of the lines are homeomorphic.
So the generic splitting type, the stability and the semistability of $\TA{\A}$ are not determined by the topology of the complement of the arrangement, nor by the topology of its embedding in the plane (Remarks~\ref{rem:topology} and~\ref{rem:zariski}).

The arrangements of Theorems~\ref{thm:21} and~\ref{thm:family}, and those which are obtained from them by deleting lines, are \emph{triangular} in the sense of Marchesi and Vall\`es \cite{MV}: each of their lines passes through one of three non-collinear points.
In \cite[Theorem~6.2]{MV} two triangular arrangements of $15$ lines are given which have the same numbers of points of each multiplicity, one free and the other not; their lattices are different.
By \cite[Theorem~3.2]{MV} every triangular arrangement has the same lattice as a triangular arrangement whose lines are defined by roots of unity, and it is asked in \cite[Section~7]{MV} whether freeness is preserved in this passage.
The arrangements $\A_\tau$ of Theorem~\ref{thm:21} for which $\tau$ is a root of unity are of this kind.
So the generic splitting type is not preserved in this passage, and two triangular arrangements with the same lattice whose lines are defined by roots of unity can have different generic splitting types.
For triangular arrangements which contain the three sides of the triangle, $D_0(\A)$ is, up to a shift of degrees, the module of syzygies over $S$ of three products of linear forms, one for each vertex of the triangle (Lemma~\ref{lem:syz}, which is a form of \cite[Proposition~2.2 and Remark~2.3]{MV}); this makes the base change by $\sigma_k$ transparent and reduces the computation of $\mdr$ to the question whether three points lie on a line.

\subsection*{Remarks}
(1) The proofs of Theorems~\ref{thm:21}, \ref{thm:family} and~\ref{thm:range} are elementary and do not use a computer.
We also verified Theorem~\ref{thm:21} by exact computations (Remark~\ref{rem:check}).
The statement on Rybnikov's arrangements in Remark~\ref{rem:zariski} is the result of a computation, and Section~\ref{sec:remarks} uses the theorems of \cite{AS2,AS3}, whose proofs are in part computer-assisted.

(2) By Proposition~\ref{prop:pullback}, the preimage under $\sigma_k$ of a triangular arrangement which contains the three sides is free if and only if the arrangement is free.
So the construction does not lead from a pair of arrangements with the same lattice, both free or both not free, to a counterexample to Terao's conjecture.
What Theorems~\ref{thm:21}, \ref{thm:family} and~\ref{thm:range} show is that Terao's conjecture cannot be proved by proving (GST) for all arrangements, because (GST) does not hold in general.
The implication itself holds for each number of lines separately: (GST) for arrangements of $d$ lines implies Terao's conjecture for arrangements of $d$ lines \cite[Corollary~2.3]{AS2}.
So it can still be used for the numbers of lines for which (GST) is not excluded by Theorem~\ref{thm:range}; see Remark~(5).

(3) Theorem~\ref{thm:21} disproves the equivalent conjectures \cite[Conjecture~1.5]{ADS}, \cite[Conjectures~3.7 and~3.9]{Di}, \cite[Conjecture~1.1]{AS2}, \cite[Conjecture~1.1]{DP} and \cite[Conjecture~1.2]{DP9}; for the last one, note that $\mdr(\A_{-1})=9<(21-2)/2$.
It does not contradict the results of \cite{AS2,AS3}: these concern arrangements of at most $18$ lines, pairs of arrangements with the same lattice one of which has $\kappa\le7$ \cite[Corollary~1.6]{AS3}, and free arrangements; see Section~\ref{sec:remarks}.
Let $\nu(\A)$ be the maximal dimension of a graded piece of the Jacobian module $J_Q^{\mathrm{sat}}/J_Q$ of $Q$, where $J_Q$ is the ideal generated by the partial derivatives of $Q$ and $J_Q^{\mathrm{sat}}$ is its saturation, as in \cite{DP}.
Conjecture~1.1 of \cite{DP}, the generalized Terao conjecture, states that $\nu(\A)$ is determined by $L(\A)$, and it is noted there that this is equivalent to a positive answer to \cite[Question~7.12]{CHMN}.
Indeed, the formula \cite[(1.2)]{DP} can be written as
\[
\nu(\A)=(d-1)^2-\tau(\A)-\kappa(\A)\bigl(d-1-\kappa(\A)\bigr),
\]
where the total Tjurina number $\tau(\A)=\sum_p(m_p-1)^2$ is determined by the lattice; so, for two arrangements with the same lattice, $\nu$ takes the same value if and only if $\kappa$ does.
For the arrangements of Theorem~\ref{thm:21} we have $\tau(\A)=297$, hence $\nu(\A_{-1})=400-297-9\cdot11=4$ and $\nu(\A_\tau)=400-297-10\cdot10=3$ for $\tau\neq-1$.

(4) The bundle $\TA{\A}$ of an arrangement of $d$ lines is stable if and only if $\mdr(\A)>(d-1)/2$, and semistable if and only if $\mdr(\A)\ge(d-1)/2$.
Abe conjectured that the stability and the semistability of $\TA{\A}$ are determined by $L(\A)$ \cite[Conjecture~2.9]{Ab}.
The statement on stability was disproved by Dimca and Pokora, with the two arrangements of nine lines and minimal degrees $4$ and $5$ mentioned above; both bundles are semistable \cite{DP9}.
In Theorems~\ref{thm:21} and~\ref{thm:family} one bundle is not semistable and the other one is stable, so semistability is not determined by the lattice either, and neither property is determined by the topology.
For these statements the covers $\sigma_k$ are not needed.
By Proposition~\ref{prop:Bn} the arrangements $\B_n(g)$ of $d'=4n+4$ lines have the same lattice and minimal degree $2n+1$ or $2n+2$, and $(d'-1)/2=2n+3/2$; so the bundle is not semistable in the first case and stable in the second, while the generic splitting type is $(2n+1,2n+2)$ in both.
For $n=2$ these are the arrangements of twelve lines
\[
xyz\,(x-\tau y)(x^2-\tau y^2)\,(z-y)(z^2-\tau y^2)\,(x-z)(x^2-\tau z^2),\qquad\tau\in\C\setminus\{0,1\},
\]
whose bundle is not semistable for $\tau=-1$ and stable for $\tau\neq-1$.
For odd $d\le17$ the semistability of $\TA{\A}$ is determined by the lattice, because it is equivalent to $\kappa(\A)=(d-1)/2$ \cite[Theorem~1.1]{AS3}, and for $d\le8$ the minimal degree itself is determined by the lattice \cite{DPZ}.
The remaining case with fewer than twelve lines is that of ten lines, for which we do not know whether semistability is determined by the lattice.

(5) The smallest number of lines of two arrangements with the same lattice and different generic splitting types is $19$ or $21$ (Corollary~\ref{cor:parity}); the lower bound $19$ is the theorem of \cite{AS3}.
We do not know whether the generic splitting type is determined by the lattice for arrangements of $19$ lines; if it is, then it is also for arrangements of $20$ lines.
Nor do we know the answer for the other numbers of lines which are not covered by Theorem~\ref{thm:range}, namely $22,\dots,28$, $32,\dots,36$, $44$ and $52$; see Section~\ref{sec:remarks}.

\subsection*{Organization of the paper}
In Section~\ref{sec:tri} we consider the triangular arrangements $\A(U,V,W)$ which contain the three sides of the triangle.
Their lattice is determined by the triples $(u,v,w)$ of parameters with $uvw=1$ (Lemma~\ref{lem:lattice}), the module $D_0$ is, up to a shift, a module of syzygies of three products of linear forms (Lemma~\ref{lem:syz}), and its minimal degree is given by the least degree of a curve through a finite set of points $Z$ (Lemma~\ref{lem:pencil}).
In Section~\ref{sec:kummer} we study the preimage of such an arrangement under $\sigma_k$: Proposition~\ref{prop:pullback} gives the minimal free resolution of its module $D_0$, and Proposition~\ref{prop:lattice} gives a condition under which two preimages have the same lattice.
In Section~\ref{sec:family} we introduce the arrangements $\B_n(g)$, determine their lattices and their modules $D_0$ (Proposition~\ref{prop:Bn}), and prove Theorems~\ref{thm:family} and~\ref{thm:21}.
In Section~\ref{sec:range} we add general lines and delete lines, and prove Theorem~\ref{thm:range}; we show that the bound on the number of these lines cannot be improved (Remark~\ref{rem:sharp}), and we discuss the topology of the arrangements (Remarks~\ref{rem:topology} and~\ref{rem:zariski}).
Section~\ref{sec:21} describes the arrangements of $21$ lines explicitly, gives a direct verification of the two minimal degrees, and reports on the computations (Remark~\ref{rem:check}).
Section~\ref{sec:remarks} explains why the construction gives no examples with fewer than $21$ lines, shows that two arrangements with the same lattice, different generic splitting types and an even number $d$ of lines give such arrangements with $d-1$ and with $d+1$ lines (Proposition~\ref{prop:neighbours} and Corollary~\ref{cor:parity}), relates the examples to the results of \cite{AS2,AS3,DP}, and states two questions.

\section{Triangular arrangements containing the triangle}\label{sec:tri}

For finite subsets $U,V,W$ of $\C^*$ let $\A(U,V,W)$ be the arrangement which consists of the lines
\[
y=ux\ \ (u\in U),\qquad z=vy\ \ (v\in V),\qquad x=wz\ \ (w\in W)
\]
and of the three lines $x=0$, $y=0$, $z=0$.
It has $|U|+|V|+|W|+3$ lines.
The lines $y=ux$ pass through $P_1=(0:0:1)$, the lines $z=vy$ through $P_2=(1:0:0)$ and the lines $x=wz$ through $P_3=(0:1:0)$.
We put
\[
f_U=\prod_{u\in U}(y-ux),\qquad f_V=\prod_{v\in V}(z-vy),\qquad f_W=\prod_{w\in W}(x-wz).
\]

\begin{lemma}\label{lem:lattice}
The lines $z=vy$ and $x=wz$ meet in the point $q_{v,w}=(vw:1:v)$, and the three lines $y=ux$, $z=vy$, $x=wz$ pass through one point if and only if $uvw=1$.
If $\A(U',V',W')$ is a second arrangement of this form and there are bijections $U\to U'$, $V\to V'$, $W\to W'$, written $\ell\mapsto\hat\ell$, such that $\hat u\hat v\hat w=1$ if and only if $uvw=1$, then $L(\A(U,V,W))\cong L(\A(U',V',W'))$.
\end{lemma}

\begin{proof}
The first statement is a computation.
The intersection points of $\A(U,V,W)$ are the points $P_1,P_2,P_3$, of multiplicities $|U|+2$, $|V|+2$, $|W|+2$; the points $(1:u:0)$, $(0:1:v)$ and $(w:0:1)$ on the three sides, which are double points; and points outside the triangle $xyz=0$.
A point outside the triangle lies on at most one line through each $P_i$.
So the lattice is determined by the numbers $|U|,|V|,|W|$ and by the set of triples $(u,v,w)$ with $uvw=1$.
\end{proof}

The next lemma is a version, for modules, of the exact sequence $0\to\TA{\A}\to\cO(-a)\oplus\cO(-b)\oplus\cO(-c)\to I_T(-1)\to0$ of \cite[Proposition~2.2]{MV}, in which $T$ is the set of triple points outside the triangle, and of the isomorphism of modules of syzygies which is noted in \cite[Remark~2.3]{MV}; we include the short proof.

\begin{lemma}\label{lem:syz}
Let $\A=\A(U,V,W)$, and let $N(\A)\subset S^3$ be the graded module of the triples $(p_1,p_2,p_3)$ with $p_1\in(f_U)$, $p_2\in(f_V)$, $p_3\in(f_W)$ and $p_1+p_2+p_3=0$.
Every $\theta\in D(\A)$ can be written as $\theta=xa\,\partial_x+yb\,\partial_y+zc\,\partial_z$ with $a,b,c\in S$, and the map $\theta\mapsto(b-a,\,c-b,\,a-c)$ induces isomorphisms of graded $S$-modules
\[
D_0(\A)\ \cong\ D(\A)/S\theta_E\ \cong\ N(\A)(-1).
\]
In particular $\mdr(\A)-1$ is the least degree of a non-zero element of $N(\A)$.
Moreover $(p_1,p_2,p_3)\mapsto(p_1/f_U,\,p_2/f_V,\,p_3/f_W)$ identifies $N(\A)$ with the module of syzygies of $f_U,f_V,f_W$, graded as a submodule of $S(-|U|)\oplus S(-|V|)\oplus S(-|W|)$.
\end{lemma}

\begin{proof}
Since $x=0$, $y=0$ and $z=0$ are lines of $\A$, a derivation $\theta\in D(\A)$ satisfies $\theta(x)\in xS$, $\theta(y)\in yS$ and $\theta(z)\in zS$, so it has the stated form.
For $u\in U$ we have
\[
\theta(y-ux)=yb-uxa=(y-ux)\,b+ux\,(b-a),
\]
which is divisible by $y-ux$ if and only if $b-a$ is.
Hence $\theta$ is tangent to the lines $y=ux$, $u\in U$, if and only if $f_U$ divides $b-a$.
In the same way $\theta(z-vy)=(z-vy)\,c+vy\,(c-b)$ and $\theta(x-wz)=(x-wz)\,a+wz\,(a-c)$, so the conditions for the other lines are $f_V\mid c-b$ and $f_W\mid a-c$.
Thus $\theta\mapsto(b-a,c-b,a-c)$ maps $D(\A)_e$ to $N(\A)_{e-1}$.
Its kernel consists of the derivations with $a=b=c$, which are the multiples of $\theta_E$, and it is surjective, because $(p_1,p_2,p_3)\in N(\A)$ is the image of $y\,p_1\,\partial_y+z\,(p_1+p_2)\,\partial_z$.
Finally $D(\A)=S\theta_E\oplus D_0(\A)$.
\end{proof}

The next lemma is, for the arrangements $\A(U,V,W)$ and the point $P_1$, the exact sequence $0\to\cO(m-d)\to\TA{\A}\to I_\Gamma(1-m)\to0$ which Faenzi and Vall\`es attach to a point of multiplicity $m$ of an arrangement, see the proof of Theorem~2 in \cite{FV}; here $m=|U|+2$ and $d-m=|V|+|W|+1$.
Let
\[
Z=Z(\A)=\{q_{v,w}\ :\ v\in V,\ w\in W,\ (vw)^{-1}\notin U\}
\]
be the set of the points $q_{v,w}$ which lie on no line $y=ux$ of $\A$, let $I_Z\subset S$ be its homogeneous ideal, and let $\alpha(Z)$ be the least degree of a curve which contains $Z$, with $\alpha(\emptyset)=0$.

\begin{lemma}\label{lem:pencil}
Let $\A=\A(U,V,W)$ with $V$ and $W$ not empty.
The map $(p_1,p_2,p_3)\mapsto p_1/f_U$ gives an exact sequence of graded $S$-modules
\[
0\to S(-|V|-|W|)\to N(\A)\to I_Z(-|U|)\to0,
\]
in which the first map sends $1$ to $(0,\,f_Vf_W,\,-f_Vf_W)$.
In particular
\begin{equation}\label{eq:mdr}
\mdr(\A)=\min\bigl\{\,|V|+|W|+1,\ |U|+1+\alpha(Z)\bigr\}.
\end{equation}
\end{lemma}

\begin{proof}
If $(0,p_2,p_3)\in N(\A)$, then $p_2=-p_3$ is divisible by $f_V$ and by $f_W$, which have no common factor; so the kernel of the map is generated by $(0,f_Vf_W,-f_Vf_W)$.
A form $H$ is in the image if and only if $f_UH\in(f_V,f_W)$.
The curves $f_V=0$ and $f_W=0$ have degrees $|V|$ and $|W|$ and meet in the $|V|\,|W|$ distinct points $q_{v,w}$, hence transversally and nowhere else, by B\'ezout's theorem.
Therefore $(f_V,f_W)$, which is a saturated ideal because $f_V,f_W$ is a regular sequence, is the homogeneous ideal of the set of these points, and $f_UH\in(f_V,f_W)$ if and only if $H$ vanishes at those $q_{v,w}$ at which $f_U$ does not vanish.
By Lemma~\ref{lem:lattice} these are the points of $Z$.
This gives the exact sequence.
By Lemma~\ref{lem:syz}, $\mdr(\A)-1$ is the least degree of a non-zero element of $N(\A)$, and the sequence shows that this is $\min\{|V|+|W|,\ |U|+\alpha(Z)\}$.
\end{proof}

\section{Base change by \texorpdfstring{$\sigma_k$}{sigma k}}\label{sec:kummer}

Let $k\ge1$.
For $\A'=\A(U',V',W')$ we put $\sigma_k^*\A'=\A(U,V,W)$, where
\[
U=\{u:u^k\in U'\},\qquad V=\{v:v^k\in V'\},\qquad W=\{w:w^k\in W'\}.
\]
Its lines are the lines contained in the preimage under $\sigma_k$ of the union of the lines of $\A'$, and it has $k(|\A'|-3)+3$ lines.
For example $\sigma_k^*\A(M,1,3)=\A(kM,1,3)$, where $\A(M,1,3)=\A(\mu_M,\mu_M,\mu_M)$ and $\mu_M$ is the group of $M$-th roots of unity.

\begin{proposition}\label{prop:pullback}
Let $\A'=\A(U',V',W')$ and $\A=\sigma_k^*\A'$.
The module $D_0(\A')$ is reflexive, being the module of syzygies of the three partial derivatives of the defining polynomial, so it has projective dimension at most $1$.
If
\[
0\to\bigoplus_jS(-b_j)\to\bigoplus_iS(-a_i)\to D_0(\A')\to0
\]
is a minimal free resolution, then $D_0(\A)$ has a minimal free resolution
\[
0\to\bigoplus_jS\bigl(-k(b_j-1)-1\bigr)\to\bigoplus_iS\bigl(-k(a_i-1)-1\bigr)\to D_0(\A)\to0 .
\]
In particular
\begin{equation}\label{eq:pullback}
\mdr(\sigma_k^*\A')=k\,\bigl(\mdr(\A')-1\bigr)+1 ,
\end{equation}
and $\sigma_k^*\A'$ is free if and only if $\A'$ is free.
\end{proposition}

\begin{proof}
Let $\varphi\colon S\to S$ be the homomorphism of $\C$-algebras with $\varphi(x)=x^k$, $\varphi(y)=y^k$, $\varphi(z)=z^k$.
It multiplies degrees by $k$, and $S$ is a free module over the subring $\varphi(S)$, with basis the monomials $\mu=x^iy^jz^l$, $0\le i,j,l<k$.
So every $p\in S$ can be written as $p=\sum_\mu\mu\,\varphi(p_\mu)$ with unique $p_\mu\in S$.
Since $\prod_{u^k=u'}(y-ux)=y^k-u'x^k$, we have $f_U=\varphi(f_{U'})$, and likewise $f_V=\varphi(f_{V'})$ and $f_W=\varphi(f_{W'})$.
Hence $p\in(f_U)$ if and only if $p_\mu\in(f_{U'})$ for all $\mu$, and similarly for $V$ and $W$, so that
\[
N(\A)=\bigoplus_\mu\ \mu\cdot\varphi\bigl(N(\A')\bigr),
\]
where $\varphi$ is applied to each entry of a triple.
In other words, $N(\A)$ is obtained from $N(\A')$ by the base change $\varphi$, that is, $N(\A)\cong N(\A')\otimes_{S,\varphi}S$; under this base change $S(-e)$ becomes $S(-ke)$.
This base change is exact, because $S$ is free over $\varphi(S)$, and it maps the ideal $(x,y,z)$ into itself; so it transforms a minimal free resolution of $N(\A')$ into a minimal free resolution of $N(\A)$, in which a generator of degree $e$ is replaced by a generator of degree $ke$.
By Lemma~\ref{lem:syz}, a generator of degree $a$ of $D_0(\A')$ corresponds to a generator of degree $a-1$ of $N(\A')$, and a generator of degree $k(a-1)$ of $N(\A)$ to a generator of degree $k(a-1)+1$ of $D_0(\A)$.
\end{proof}

In terms of bundles, Proposition~\ref{prop:pullback} says that $\TA{\sigma_k^*\A'}(1)\cong\sigma_k^*\bigl(\TA{\A'}(1)\bigr)$.
The morphism $\sigma_k$ is branched along the triangle $xyz=0$, and this is why the three sides are required to be lines of the arrangement.
The decomposition of $S$ over $\varphi(S)=\C[x^k,y^k,z^k]$ was used by Artal Bartolo, Gorrochategui, Luengo and Melle-Hern\'andez to compute the Jacobian syzygies of the preimages under $\sigma_k$ of certain plane curves \cite[Section~3]{ABGLM}.

\begin{proposition}\label{prop:lattice}
Let $\A'=\A(U',V',W')$ and $\A''=\A(U'',V'',W'')$, with bijections $U'\to U''$, $V'\to V''$, $W'\to W''$, written $\ell\mapsto\hat\ell$, such that $\hat u\hat v\hat w=1$ if and only if $uvw=1$.
Assume that there is a map $\psi\colon U'\sqcup V'\sqcup W'\to\C^*$ such that
\[
\psi(\ell)^k=\hat\ell/\ell\ \text{ for all }\ell,\qquad\text{and}\qquad\psi(u)\psi(v)\psi(w)=1\ \text{ whenever }uvw=1 .
\]
Then $L(\sigma_k^*\A')\cong L(\sigma_k^*\A'')$.
\end{proposition}

\begin{proof}
Let $\sigma_k^*\A'=\A(U,V,W)$ and $\sigma_k^*\A''=\A(\widehat U,\widehat V,\widehat W)$.
For $a\in U$ put $\Phi(a)=a\,\psi(a^k)$.
Then $\Phi(a)^k=\widehat{a^k}\in U''$, so $\Phi(a)\in\widehat U$.
The map $\Phi\colon U\to\widehat U$ is injective, since $\Phi(a)$ determines $\widehat{a^k}$, hence $a^k$, hence $a=\Phi(a)/\psi(a^k)$; as both sets have $k\,|U'|$ elements, it is bijective.
Define $\Phi$ on $V$ and on $W$ in the same way.
For $(a,b,c)\in U\times V\times W$,
\[
\Phi(a)\Phi(b)\Phi(c)=abc\cdot\psi(a^k)\,\psi(b^k)\,\psi(c^k).
\]
If $a^kb^kc^k=1$, the last three factors have product $1$, so $\Phi(a)\Phi(b)\Phi(c)=1$ if and only if $abc=1$.
If $a^kb^kc^k\neq1$, then $abc\neq1$, and $(\Phi(a)\Phi(b)\Phi(c))^k=\widehat{a^k}\,\widehat{b^k}\,\widehat{c^k}\neq1$, so $\Phi(a)\Phi(b)\Phi(c)\neq1$.
The statement follows from Lemma~\ref{lem:lattice}.
\end{proof}

\begin{remark}\label{rem:psi}
The triples $(a,b,c)$ with $abc=1$ in $\sigma_k^*\A'$ are determined by the triples $(u,v,w)$ with $uvw=1$ in $\A'$ together with the $k$-th roots of unity $r_ur_vr_w$, for chosen $k$-th roots $r_\ell$ of the parameters $\ell$; so the lattice of $\sigma_k^*\A'$ is not, a priori, determined by the lattice of $\A'$, and this is the role of the map $\psi$.
The hypothesis of Proposition~\ref{prop:lattice} holds when $\A'$ and $\A''$ are joined by a continuous path of arrangements $\A(U_t,V_t,W_t)$, $0\le t\le1$, along which the set of triples with $uvw=1$ is constant: one takes for $\psi(\ell)$ the value at $t=1$ of the continuous $k$-th root of $\ell(t)/\ell(0)$ which is $1$ at $t=0$.
\end{remark}

\section{The arrangements \texorpdfstring{$\B_n(g)$}{Bn(g)} and the proof of the theorems}\label{sec:family}

Let $n\ge2$ and $g\in\C^*$, and put
\begin{align*}
V&=\{1,\ g,\ -g\}, & W_n&=\{1\}\cup\{\pm g^a:1\le a\le n-1\},\\
&& U_n^{-1}&=\{g^n\}\cup\{\pm g^a:1\le a\le n-1\},
\end{align*}
where $U_n^{-1}$ is the set of the inverses of the elements of $U_n$, and
\[
\B_n(g)=\A(U_n,V,W_n).
\]
We say that $g$ is \emph{general} if $g^j\neq\pm1$ for $1\le j\le n$.
Up to constants, the forms of Section~\ref{sec:tri} are
\begin{align*}
f_{U_n}&=(x-g^ny)\prod_{a=1}^{n-1}(x^2-g^{2a}y^2), & f_V&=(z-y)(z^2-g^2y^2),\\
f_{W_n}&=(x-z)\prod_{a=1}^{n-1}(x^2-g^{2a}z^2).
\end{align*}

\begin{proposition}\label{prop:Bn}
Let $n\ge2$, and let $g$ be general or a primitive $2n$-th root of unity.
\begin{enumerate}
\item[\textup{(i)}] $\B_n(g)$ is an arrangement of $4n+4$ lines.
The set of triples $(u,v,w)\in U_n\times V\times W_n$ with $uvw=1$, written in terms of the expressions $\pm g^a$ which define the three sets, does not depend on $g$, and for these triples the exponent of $vw$ is the sum of the exponents of $v$ and of $w$ and is equal to the exponent of $u^{-1}$.
\item[\textup{(ii)}] The set $Z(\B_n(g))$ consists of the three points
\[
q_{1,1}=(1:1:1),\qquad q_{g,-g^{n-1}}=(-g^n:1:g),\qquad q_{-g,g^{n-1}}=(-g^n:1:-g),
\]
which are on a line if and only if $g^n=-1$.
\item[\textup{(iii)}] If $g$ is a primitive $2n$-th root of unity, then $\mdr(\B_n(g))=2n+1$, and $D_0(\B_n(g))$ has three generators, of degrees $2n+1$, $2n+3$, $2n+3$, and one relation, of degree $2n+4$.
If $g$ is general, then $\mdr(\B_n(g))=2n+2$, and $D_0(\B_n(g))$ has three generators of degree $2n+2$ and one relation of degree $2n+3$.
\end{enumerate}
\end{proposition}

\begin{proof}
(i) Consider the expressions $\varepsilon g^a$ with $\varepsilon=\pm1$ and $0\le a\le n$.
Two different expressions have the same value only if $g^j=\pm1$ for some $1\le j\le n$.
This does not happen if $g$ is general, and if $g$ is a primitive $2n$-th root of unity it happens exactly for the pairs $\{g^0,-g^n\}$ and $\{-g^0,g^n\}$.
The expression $-g^0$ occurs in none of the sets $V$, $W_n$, $U_n^{-1}$; the expressions $\pm g^n$ do not occur in $V$ and $W_n$, whose exponents are at most $n-1$ because $n\ge2$; and $-g^n$ and $g^0$ do not occur in $U_n^{-1}$.
So none of the three sets contains both expressions of one of the two pairs: the elements listed in each set are distinct, and $\B_n(g)$ has $(2n-1)+3+(2n-1)+3$ lines.
Multiplying out, the products $vw$ are given by the expressions $g^a$, $0\le a\le n$, and $-g^a$, $1\le a\le n$, the exponents being added; the expression $g^0$ is obtained only from $(v,w)=(1,1)$, and $-g^n$ only from $(g,-g^{n-1})$ and $(-g,g^{n-1})$.
If a product $vw$ is equal to an element of $U_n^{-1}$ and the two expressions are different, then they form one of the two pairs above; but $g^0$ and $-g^n$ do not occur in $U_n^{-1}$, and $-g^0$ is not the expression of a product.
Hence $vw\in U_n^{-1}$ if and only if the expression of $vw$ is one of those which define $U_n^{-1}$, that is, if and only if it is different from $g^0$ and $-g^n$.
This proves (i).

(ii) By the proof of (i), the pairs $(v,w)$ with $vw\notin U_n^{-1}$ are $(1,1)$, $(g,-g^{n-1})$ and $(-g,g^{n-1})$.
The last two of the three points span the line $x=-g^ny$, which contains $(1:1:1)$ if and only if $g^n=-1$.

(iii) We have $|U_n|=2n-1$ and $|V|+|W_n|=2n+2$, and $\alpha(Z)$ is $1$ if $g^n=-1$ and $2$ if $g$ is general.
So \eqref{eq:mdr} gives the two values of $\mdr$.
Put $N=N(\B_n(g))$ and consider the exact sequence of Lemma~\ref{lem:pencil},
\[
0\to S(-2n-2)\to N\to I_Z(1-2n)\to0 .
\]
Let $e_0$ be the image of $1\in S(-2n-2)$.
The module $N$ is generated by $e_0$ and by lifts $h_i$ of generators $c_i$ of $I_Z(1-2n)$.
A relation $be_0+\sum_ia_ih_i=0$ gives the relation $\sum_ia_ic_i=0$; conversely, if $\sum_ia_ic_i=0$, then $\sum_ia_ih_i=-be_0$ for a unique $b\in S$, because $e_0$ generates a free submodule.
So the relations between $e_0$ and the $h_i$ correspond bijectively to the relations between the $c_i$.

If $g^n=-1$, the ideal $I_Z$ of three points on a line is generated by a linear form and a cubic, with one relation of degree $4$.
So $N$ is generated by three elements of degrees $2n$, $2n+2$, $2n+2$, with one relation of degree $2n+3$; this presentation is minimal because the degree of the relation is larger than the degrees of the generators.

If $g$ is general, $I_Z$ is generated by three conics $c_1,c_2,c_3$, and the relations between them are generated by two linear relations $R_1,R_2$.
Let $h_1,h_2,h_3\in N_{2n+1}$ be lifts of the conics.
Then $R_j(h_1,h_2,h_3)=\lambda_je_0$ with $\lambda_j\in\C$, and these two relations generate the relations between $e_0,h_1,h_2,h_3$.
If $\lambda_1=\lambda_2=0$, the submodule generated by $h_1,h_2,h_3$ maps isomorphically onto $I_Z(1-2n)$, and $N\cong S(-2n-2)\oplus I_Z(1-2n)$; this is impossible, because $N\cong D_0(\B_n(g))(1)$ is a reflexive module and $I_Z$ is not, its bidual being $S$.
So $e_0$ is a combination of $h_1,h_2,h_3$, and $N$ is generated by $h_1,h_2,h_3$ with the single relation $\lambda_2R_1-\lambda_1R_2$ of degree $2n+2$, which is not zero because $R_1$ and $R_2$ are linearly independent.
The statements on $D_0=N(-1)$ follow.
\end{proof}

In the terminology of Dimca and Sticlaru \cite{DSn}, the arrangement $\B_n(g)$ is nearly free in both cases, with exponents $(2n+1,2n+3)$ and $(2n+2,2n+2)$ respectively.

\begin{proof}[Proof of Theorem~\ref{thm:family}]
Let $g_0$ be a primitive $2n$-th root of unity and let $g$ be general.
Put $\A_0=\sigma_k^*\B_n(g_0)$ and $\A_1=\sigma_k^*\B_n(g)$; these arrangements have $k(4n+1)+3$ lines.
By Proposition~\ref{prop:Bn}(i), sending the parameter of $\B_n(g_0)$ given by an expression to the parameter of $\B_n(g)$ given by the same expression defines bijections $\ell\mapsto\hat\ell$ as in Proposition~\ref{prop:lattice}.
For a parameter $\ell$ let $j(\ell)=a$ if $\ell\in V\cup W_n$ is given by $\pm g^a$, and $j(\ell)=-a$ if $\ell\in U_n$ and $\ell^{-1}$ is given by $\pm g^a$.
Here the parameters are regarded as labelled by their pencils, so that $j$ is a function on the disjoint union $U_n\sqcup V\sqcup W_n$, as in Proposition~\ref{prop:lattice}; the same complex number may be a parameter of two pencils.
Then $\hat\ell/\ell=(g/g_0)^{j(\ell)}$, and $j(u)+j(v)+j(w)=0$ whenever $uvw=1$, by Proposition~\ref{prop:Bn}(i).
Choose $c\in\C^*$ with $c^k=g/g_0$ and put $\psi(\ell)=c^{\,j(\ell)}$.
Proposition~\ref{prop:lattice} gives $L(\A_0)\cong L(\A_1)$.
By Proposition~\ref{prop:Bn}(iii) and \eqref{eq:pullback},
\[
\mdr(\A_0)=2kn+1,\qquad\mdr(\A_1)=k(2n+1)+1,
\]
and $(d-1)/2=2kn+1+k/2$.
The generic splitting types follow from \eqref{eq:k}.
Since $c_1(\TA{\A})=1-d$ and $H^0(\TA{\A}(r))=D_0(\A)_r$, the bundle $\TA{\A}$ is stable if and only if $\mdr(\A)>(d-1)/2$, and semistable if and only if $\mdr(\A)\ge(d-1)/2$.
Neither arrangement is free, by Propositions~\ref{prop:Bn}(iii) and~\ref{prop:pullback}.
\end{proof}

\begin{corollary}\label{cor:res}
In the situation of the proof of Theorem~\ref{thm:family}, $D_0(\A_0)$ has three generators, of degrees $2kn+1$, $k(2n+2)+1$, $k(2n+2)+1$, and one relation of degree $k(2n+3)+1$, and $D_0(\A_1)$ has three generators of degree $k(2n+1)+1$ and one relation of degree $k(2n+2)+1$.
\end{corollary}

\begin{proof}
This follows from Propositions~\ref{prop:Bn}(iii) and~\ref{prop:pullback}.
\end{proof}

\begin{proof}[Proof of Theorem~\ref{thm:21}]
Let $n=k=2$ and $\tau=g^2$.
By the formulas for $f_{U_2}$, $f_V$, $f_{W_2}$ above, $\B_2(g)$ is defined by
\[
xyz\,(x-\tau y)(x^2-\tau y^2)\,(z-y)(z^2-\tau y^2)\,(x-z)(x^2-\tau z^2),
\]
so $\sigma_2^*\B_2(g)=\A_\tau$.
Moreover $g$ is general if and only if $\tau\neq\pm1$, and $g$ is a primitive fourth root of unity if and only if $\tau=-1$.
So (a), (b) and (c) follow from Theorem~\ref{thm:family}, its proof, and Corollary~\ref{cor:res}; any two values $\tau\neq-1$ are compared through $\tau=-1$.
The multiplicities of the points $P_i$ are $|U|+2=|V|+2=|W|+2=8$.
The six pairs $(v,w)$ with $vw\in U_2^{-1}$ give six triple points of $\B_2(g)$ outside the triangle, each of which has four preimages under $\sigma_2$; the number of double points is $\binom{21}2-3\binom82-24\binom32=54$.
\end{proof}

\section{Other numbers of lines}\label{sec:range}

The following lemma is known: the two inequalities are \cite[Proposition~2.12(1)]{ADS} and \cite[Proposition~2.9(i)]{AS2}, and the statement on a general line is \cite[Proposition~4.15(2)]{ADS}.
We include a proof.

\begin{lemma}\label{lem:adddel}
Let $\A$ be an arrangement of $d\ge2$ lines and let $H$ be a line which is not in $\A$.
Then
\[
\mdr(\A)\ \le\ \mdr(\A\cup\{H\})\ \le\ \mdr(\A)+1 .
\]
If $H$ meets the lines of $\A$ in $d$ different points, then $\mdr(\A\cup\{H\})=\mdr(\A)+1$.
\end{lemma}

\begin{proof}
Let $\theta\in D(\A\cup\{H\})$ be homogeneous of degree $r$ and not a multiple of $\theta_E$.
Then $\theta\in D(\A)$, and its component in $D_0(\A)$ is a non-zero element of degree $r$; this gives the first inequality.
Let $\theta\in D_0(\A)$ be non-zero of degree $r$.
Then $\alpha_H\theta\in D(\A\cup\{H\})$ has degree $r+1$, and it is not a multiple of $\theta_E$: otherwise $\alpha_H\theta=f\theta_E$, the form $\alpha_H$ divides $f$ because the coefficients $x,y,z$ of $\theta_E$ have no common factor, and $\theta\in S\theta_E\cap D_0(\A)=0$.
This gives the second inequality.

Assume that $H$ meets the lines of $\A$ in $d$ different points, and that there is a $\theta\in D(\A\cup\{H\})$ of degree $r=\mdr(\A)$ which is not a multiple of $\theta_E$.
We have $r\le d-2$: if $P$ is an intersection point of $\A$, $G$ is the product of the forms $\alpha_{H'}$ of the lines of $\A$ which do not contain $P$, and $\partial_P$ is the derivation with constant coefficients in the direction of $P$, then $G\,\partial_P\in D(\A)$ has degree at most $d-2$ and is not a multiple of $\theta_E$.
Choose coordinates with $H=\{z=0\}$.
Since $\theta(z)\in zS$, the derivation $\theta$ induces a derivation $\bar\theta$ of $\C[x,y]$, of degree $r$, which preserves the $d$ pairwise non-proportional linear forms $\alpha_{H'}(x,y,0)$, $H'\in\A$.
The derivations of $\C[x,y]$ which preserve $d$ lines through the origin form a free module with generators of degrees $1$ and $d-1$, the first one being $x\partial_x+y\partial_y$; as $r\le d-2$, we get $\bar\theta=\bar f\,(x\partial_x+y\partial_y)$ with $\bar f\in\C[x,y]$.
Hence $\theta-\bar f\theta_E=z\,\theta'$ for a derivation $\theta'$ of degree $r-1$, which belongs to $D(\A)$ because $z$ is prime to the forms $\alpha_{H'}$, and which is not a multiple of $\theta_E$.
This contradicts $r=\mdr(\A)$.
\end{proof}

\begin{proposition}\label{prop:range}
Let $\A_0$, $\A_1$ be the arrangements of the proof of Theorem~\ref{thm:family}, with $d_0=k(4n+1)+3$ lines, and let $0\le e\le k-2$.
\begin{enumerate}
\item[\textup{(i)}] Let $H_1,\dots,H_e$ be lines which contain no intersection point of $\A_0$ or of $\A_1$ and which meet in $\binom e2$ points outside the lines of $\A_0$ and $\A_1$, and put $\A_i^+=\A_i\cup\{H_1,\dots,H_e\}$.
Then $L(\A_0^+)\cong L(\A_1^+)$ and $\kappa(\A_0^+)<\kappa(\A_1^+)$.
\item[\textup{(ii)}] Let $\A_0^-$ be obtained from $\A_0$ by deleting $e$ lines, and let $\A_1^-$ be obtained from $\A_1$ by deleting the lines which correspond to them under the isomorphism $L(\A_0)\cong L(\A_1)$.
Then $L(\A_0^-)\cong L(\A_1^-)$ and $\kappa(\A_0^-)<\kappa(\A_1^-)$.
\end{enumerate}
\end{proposition}

\begin{proof}
Put $r_0=\mdr(\A_0)=2kn+1$.
Then $\mdr(\A_1)=r_0+k$ and $d_0-1=2r_0+k$.
The statements on the lattices are clear: in (i) the new lines meet each other and the lines of $\A_i$ in double points.

(i) By Lemma~\ref{lem:adddel}, $\mdr(\A_0^+)\le r_0+e$ and $\mdr(\A_1^+)\ge r_0+k$.
The number of lines is $d_0+e$, so by \eqref{eq:k}
\[
\kappa(\A_0^+)\le r_0+e\qquad\text{and}\qquad \kappa(\A_1^+)\ \ge\ \min\bigl\{r_0+k,\ r_0+\lfloor (k+e)/2\rfloor\bigr\}.
\]
Since $e\le k-2$, we have $k>e$ and $\lfloor (k+e)/2\rfloor\ge e+1$.

(ii) By Lemma~\ref{lem:adddel}, $\mdr(\A_0^-)\le r_0$ and $\mdr(\A_1^-)\ge r_0+k-e$.
The number of lines is $d_0-e$, so
\[
\kappa(\A_0^-)\le r_0\qquad\text{and}\qquad \kappa(\A_1^-)\ \ge\ \min\bigl\{r_0+k-e,\ r_0+\lfloor (k-e)/2\rfloor\bigr\}=r_0+\lfloor (k-e)/2\rfloor ,
\]
and $\lfloor (k-e)/2\rfloor\ge1$.

None of the arrangements $\A_i^\pm$ is free.
Indeed, the inequalities above give $\mdr(\A_1^\pm)>(d-1)/2$, where $d$ is the number of lines, whereas a free arrangement of $d$ lines has $\mdr\le(d-1)/2$; and $\kappa(\A_0^\pm)<\kappa(\A_1^\pm)$ gives $\nu(\A_0^\pm)>\nu(\A_1^\pm)\ge0$ by the formula of Remark~(3) of the introduction, whereas $\nu=0$ for a free arrangement.
\end{proof}

\begin{proof}[Proof of Theorem~\ref{thm:range}]
By Proposition~\ref{prop:range} there are pairs with $d$ lines for $d_0-(k-2)\le d\le d_0+(k-2)$, that is, for $4kn+5\le d\le 4kn+2k+1$.
For $n=2$ these are the intervals $[8k+5,\,10k+1]$: the number $21$, and the intervals $[29,31]$, $[37,41]$, $[45,51]$, $[53,61]$, $[61,71]$, \dots
For $k\ge6$ we have $8(k+1)+5\le10k+2$, so the intervals with $k\ge6$ cover all $d\ge53$.
For $n=3$ and $k=3$ we get $[41,43]$.
\end{proof}

\begin{remark}\label{rem:sharp}
The bound $e\le k-2$ in Proposition~\ref{prop:range} cannot be improved: for $e=k-1$ the two arrangements have the same generic splitting type.

In (i), the last statement of Lemma~\ref{lem:adddel} gives $\mdr(\A_i^+)=\mdr(\A_i)+e$ for every $e\ge0$.
So for $e\le k-2$ the generic splitting types of $\A_0^+$ and $\A_1^+$ are given by $\kappa(\A_0^+)=r_0+e$ and $\kappa(\A_1^+)=r_0+\lfloor (k+e)/2\rfloor$, and for $e=k-1$ we get $\kappa(\A_0^+)=\kappa(\A_1^+)=r_0+k-1$.

In (ii), let $e=k-1$, so that $\A_i^-$ has $2r_0+2$ lines.
Then $\kappa(\A_1^-)=r_0$, because $\mdr(\A_1^-)\ge r_0+1$.
Every line $z=vy$ of $\B_n(g_0)$ contains exactly one point of $Z$ (Proposition~\ref{prop:Bn}(ii)), hence $2n-2$ triple points outside the triangle, and by the proof of Proposition~\ref{prop:Bn}(i) every line $y=ux$ or $x=wz$ contains at least two of them.
A line of $\A_0$ which is not a side lies over one of these lines and contains $k$ preimages of each of its triple points.
Counting the lines which it meets, a line $z=by$ of $\A_0$ contains $2+2k(2n-1)-k(2n-2)=r_0+1$ intersection points, a line $y=ax$ or $x=cz$ contains at most $2+3k+k(2n-1)-2k=r_0+1$, and the three sides contain $k(2n-1)+2$, $k(2n-1)+2$ and $3k+2$; so every line of $\A_0$ contains at most $r_0+1$ intersection points.
By \cite[Theorem~3.1(3)]{AS2}, this implies that $\mdr(\mathcal C)=r_0$ for every sub-arrangement $\mathcal C$ of $\A_0$ with at least $2r_0+2$ lines; so $\kappa(\A_0^-)=r_0$ as well.

For instance, the pairs which we obtain in this way with $20$, $22$, $28$, $32$, $36$, $44$ and $52$ lines have the same generic splitting type.
\end{remark}

\begin{remark}\label{rem:topology}
Let $g_0$ be a primitive $2n$-th root of unity and let $g$ be general.
Choose a smooth path $t\mapsto g_t$, $0\le t\le1$, from $g_0$ to $g$ such that $g_t$ is general for $t>0$.
By Proposition~\ref{prop:Bn}(i) the arrangements $\B_n(g_t)$ have the same set of triples for all $t$, and by Proposition~\ref{prop:lattice} and Remark~\ref{rem:psi}, the arrangements $\sigma_k^*\B_n(g_t)$, $k\ge1$, whose lines depend smoothly on $t$, have the same lattice for all $t$.
The isomorphisms of lattices are those given by following each line along the path, as is required in \cite{Ra}: if $y=a_tx$, $z=b_ty$, $x=c_tz$ are lines of $\sigma_k^*\B_n(g_t)$ which depend continuously on $t$, then $(a_tb_tc_t)^k$ is either equal to $1$ for all $t$ or different from $1$ for all $t$, and in the first case $a_tb_tc_t$ is a continuous function with values in the $k$-th roots of unity, hence constant; so by Lemma~\ref{lem:lattice} the three lines are concurrent for all $t$ or for no $t$.
The same holds after deleting corresponding lines, and after adding lines which are general with respect to all the arrangements of the path.
Such lines exist: each intersection point of the arrangements of the path describes a smooth path in $\PP^2$, and the lines which pass through some point of this path form a subset of measure zero of the dual plane, being the image of a smooth map from a manifold of real dimension $3$; one avoids finitely many such subsets, and repeats the argument after each addition.
After a reparametrization we obtain a family which is defined for all $t\in\R$, constant for $t\le0$ and for $t\ge1$, and whose lines are given by linear forms with coefficients smooth in $t$; it is a lattice-isotopy in the sense of \cite{Ra}.
So for the two arrangements $\A_0$, $\A_1$ of each pair of Theorems~\ref{thm:21}, \ref{thm:family} and~\ref{thm:range}, the lines which are added in Proposition~\ref{prop:range}(i) being chosen in this way, the theorem of \cite{Ra}, which is stated there for arrangements in projective space, gives a diffeomorphism between the complements $\PP^2\setminus\bigcup_{H\in\A_0}H$ and $\PP^2\setminus\bigcup_{H\in\A_1}H$, and a homeomorphism of pairs between $\bigl(\PP^2,\bigcup_{H\in\A_0}H\bigr)$ and $\bigl(\PP^2,\bigcup_{H\in\A_1}H\bigr)$.
The same holds for the arrangements $\B_n(g_0)$ and $\B_n(g)$, which is the case $k=1$.
\end{remark}

\begin{remark}\label{rem:zariski}
By a theorem of Jiang and Yau \cite{JY}, two arrangements of lines in $\PP^2$ with homeomorphic complements have isomorphic intersection lattices.
The converse does not hold: Rybnikov \cite{Ry} constructed two arrangements of $13$ lines with the same lattice whose complements have non-isomorphic fundamental groups, see also \cite{ACCM}.
Two arrangements with the same lattice whose embeddings in $\PP^2$ are not homeomorphic are called a Zariski pair \cite{GB}.
By Remark~\ref{rem:topology}, the pairs of this paper are not Zariski pairs: the two arrangements have the same topology and different generic splitting types.

In the other direction, the graded Betti numbers of the modules of Jacobian syzygies need not distinguish the two arrangements of a Zariski pair.
In the Zariski pairs of $13$ and of $14$ lines of \cite[Theorems~2.2 and~2.6]{GB}, the two arrangements are conjugate under an automorphism of their field of definition, which is $\Q(\zeta_{10})$, resp.\ $\Q(\sqrt5)$; the second pair is obtained by adding four lines defined over $\Q$ to the two arrangements of ten lines of \cite{ACCMr}, which have conjugate equations over $\Q(\sqrt5)$.
Such a conjugation does not change the dimensions of the graded pieces of $D_0(\A)$, nor its graded Betti numbers, so the two arrangements have the same minimal degree and the same generic splitting type; it is not linear over $\C$, and we do not claim that the two modules are isomorphic.
This argument is not available for the two arrangements $R_{\omega,\omega}$ and $R_{\omega,\bar\omega}$ of Rybnikov, in the notation of \cite[Example~1.10]{ACCM}, where $\omega$ is a primitive cube root of unity: complex conjugation sends $R_{\omega,\omega}$ to $R_{\bar\omega,\bar\omega}$.
We computed their Jacobian syzygies with Macaulay2, from the equations of \cite[Examples~1.7 and~1.10]{ACCM}; there the second copy of the MacLane arrangement is moved by a projective transformation which preserves the lines $x=0$, $y=0$, $x=y$, and we took the substitutions $z\mapsto cz+ax+by$ with $(a,b,c)=(3,5,2)$, $(2,7,-3)$, $(4,9,7)$ and $(2+\omega,5,3)$.
In each of the four cases the two arrangements have $13$ lines, $15$ triple points and the same triples of concurrent lines, and for both of them the module $D_0$ is minimally generated by six elements of degree $9$, with three relations of degree $10$ and one relation of degree $12$.
The program is among the ancillary files.

So the topology of the embedding does not determine the generic splitting type, and in the examples above the graded Betti numbers of $D_0$ do not distinguish two arrangements with the same lattice and different topology.
\end{remark}

\section{The twenty-one lines}\label{sec:21}

We describe the arrangements of Theorem~\ref{thm:21} more explicitly, and we indicate how the two minimal degrees can be checked directly.

\subsection*{The lines}
Choose $s\in\C$ with $s^4=\tau$.
The arrangement $\A_\tau$ consists of the three sides $x=0$, $y=0$, $z=0$ and of the lines
\[
x=\pm s^2y,\quad x=i^{a}s\,y,\qquad z=\pm y,\quad z=i^{a}s\,y,\qquad x=\pm z,\quad x=i^{a}s\,z\qquad(0\le a\le3).
\]
The isomorphism of lattices of Theorem~\ref{thm:21}(a) sends each line to the line given by the same formula.
For $\tau=-1$ we can take $s=\zeta=e^{2\pi i/8}$, and the lines are
\[
x=\zeta^ay\ \ (a\in\{1,2,3,5,6,7\}),\qquad z=\zeta^by,\quad x=\zeta^bz\ \ (b\in\{0,1,3,4,5,7\}).
\]
Each of the $18$ lines which are not sides contains one of the points $P_i$, four triple points and five double points, and each side contains two of the points $P_i$ and six double points; so every line contains at most $10$ intersection points.

\subsection*{The minimal degrees}
By Lemma~\ref{lem:syz} and Proposition~\ref{prop:pullback} it suffices to consider the arrangement $\B_2(g)$ of $12$ lines, for which, up to constants,
\[
f_U=(x-\tau y)(x^2-\tau y^2),\qquad f_V=(z-y)(z^2-\tau y^2),\qquad f_W=(x-z)(x^2-\tau z^2).
\]
These three cubics are linearly independent, so $N(\B_2(g))_3=0$ and $\mdr(\B_2(g))\ge5$, with equality if and only if there are linear forms $L_1,L_2,L_3$, not all zero, with $L_1f_U+L_2f_V+L_3f_W=0$.
For $\tau=-1$ we have $(x-y)f_U=x^4-y^4$, $(y+z)f_V=z^4-y^4$ and $(x+z)f_W=x^4-z^4$, hence
\[
(x-y)\,f_U-(y+z)\,f_V-(x+z)\,f_W=0 .
\]
By the proof of Lemma~\ref{lem:syz}, the triple $(x^4-y^4,\,y^4-z^4,\,z^4-x^4)$ corresponds to the derivation $y(x^4-y^4)\partial_y+z(x^4-z^4)\partial_z=x^4\theta_E-(x^5\partial_x+y^5\partial_y+z^5\partial_z)$ of $\B_2(g)$, and its image $(x^8-y^8,\,y^8-z^8,\,z^8-x^8)$ under the base change to the derivation $x^8\theta_E-(x^9\partial_x+y^9\partial_y+z^9\partial_z)$ of $\A_{-1}$.
For $\tau\neq0,\pm1$, let $L_1=a_1x+a_2y+a_3z$, $L_2=b_1x+b_2y+b_3z$, $L_3=c_1x+c_2y+c_3z$.
The coefficients of $x^4$, $x^2y^2$, $x^2z^2$, $z^4$, $y^4$ and $y^2z^2$ in $L_1f_U+L_2f_V+L_3f_W$ are
\[
a_1+c_1,\quad-\tau(a_1+a_2),\quad-\tau c_1-c_3,\quad b_3+\tau c_3,\quad\tau^2a_2+\tau b_2,\quad-b_2-\tau b_3 .
\]
If they vanish, then $c_1=a_2=-a_1$, $c_3=b_2=\tau a_1$, $b_3=-\tau^2a_1$ and $\tau(\tau^2-1)\,a_1=0$, so $a_1=a_2=b_2=b_3=c_1=c_3=0$; the coefficients of $x^3y$, $x^2yz$ and $xy^2z$, which are $-\tau a_1+a_2+c_2$, $-\tau a_3-c_2$ and $-\tau(a_3+b_1)$, then give $c_2=a_3=b_1=0$.
So there is no linear syzygy, $\mdr(\B_2(g))\ge6$, and $\mdr(\A_\tau)\ge11>10$ by \eqref{eq:pullback}.
This, together with $\mdr(\A_{-1})\le9$ and with part (a) of Theorem~\ref{thm:21}, is all that is needed to see that the two generic splitting types are different.

\begin{remark}\label{rem:check}
We checked Theorem~\ref{thm:21} by exact computations.
For $\tau=-1$ and for $\tau=4$ we wrote the $21$ linear forms with coefficients in $\Z[\zeta]$, verified that their product is $\pm Q_\tau$, and verified that the bijection between the lines described above preserves the set of triples of concurrent lines; there are $192$ such triples.
For $\tau\in\{-1,\pm2,3,4,5\}$ we computed $\dim D_0(\A_\tau)_r$ for $8\le r\le13$ as the corank of an integer matrix: the dimensions are $0,1,3,6,10,17$ for $\tau=-1$ and $0,0,0,3,9,17$ for the other values, in accordance with the generators and relations of Theorem~\ref{thm:21}.
Independently, with Macaulay2 we computed minimal generators of the module of Jacobian syzygies of $Q_\tau$ for $\tau\in\{-1,\pm\tfrac12,\pm2,-3,3,\pm4,5,100,\pm i,2i,1+i,e^{2\pi i/3}\}$: their degrees are $9,13,13$ for $\tau=-1$ and $11,11,11$ for all the other values.
We also restricted a presentation of this module to a random line which meets the arrangement in $21$ distinct points and computed the splitting of the resulting bundle on $\PP^1$ directly, without using \eqref{eq:k}: it is $(9,11)$ for $\tau=-1$ and $(10,10)$ for $\tau\in\{\pm2,\pm3,4,5\}$.
Since the splitting type on a general line is the most balanced one which occurs, and $(10,10)$ is excluded for $\tau=-1$ by the derivation of degree $9$, these are the generic splitting types.
The programs, their outputs, and files which contain the $21$ lines, the $192$ triples and minimal generators of the modules of Jacobian syzygies for $\tau=-1$ and $\tau=4$ are available as ancillary files.
The ancillary files also contain exact verifications, in small cases, of formula \eqref{eq:mdr} and of Proposition~\ref{prop:pullback}, of the statement on the lattices in Theorem~\ref{thm:family} for eight pairs $(n,k)$, of the degrees of the generators in Corollary~\ref{cor:res} in four cases with $n\le3$, of Proposition~\ref{prop:range} and of the count in Remark~\ref{rem:sharp}, and of the statement on the twelve lines in Remark~(4) of the introduction, as well as the computation of Remark~\ref{rem:zariski}.
All these computations are exact, and the proofs of Theorems~\ref{thm:21}, \ref{thm:family} and~\ref{thm:range} do not depend on them.
\end{remark}

\section{Remarks and questions}\label{sec:remarks}

\subsection*{The number of lines}
Propositions~\ref{prop:pullback} and~\ref{prop:lattice} cannot give two arrangements with the same lattice, different generic splitting types and fewer than $21$ lines.
Indeed, let $\A'$, $\A''$ be as in Proposition~\ref{prop:lattice}, with $d'$ lines and $r'=\mdr(\A')<\mdr(\A'')$, and let $k\ge2$.
If $d'\ge19$, then $\sigma_k^*\A'$ has at least $35$ lines.
Let $d'\le18$.
Since $\kappa(\A')=\kappa(\A'')$ by \cite[Theorem~1.1]{AS3}, we have $r'\ge\lfloor (d'-1)/2\rfloor$, that is, $d'\le2r'+2$.
By \eqref{eq:k} and \eqref{eq:pullback}, $\kappa(\sigma_k^*\A')<\kappa(\sigma_k^*\A'')$ if and only if $k(r'-1)+1<\lfloor k(d'-3)/2\rfloor+1$, which for $d'\le2r'+2$ means that $k\ge2$ and $d'=2r'+2$.
Then $\sigma_k^*\A'$ has $k(2r'-1)+3$ lines.
If this number is at most $20$, then either it is at most $18$, which is excluded by \cite{AS3}, or $r'=1$ and $d'=4$; but an arrangement $\A(U,V,W)$ of four lines has a triple point, and its minimal degree is $1$.
For $r'=5$ and $k=2$ the number of lines is $21$.

\subsection*{Adding or deleting one line}
The next statement describes what happens to two arrangements with the same lattice and different generic splitting types when a general line is added, or a line is deleted.

\begin{proposition}\label{prop:neighbours}
Let $\A$ and $\B$ be arrangements of $d$ lines, let $\varphi\colon L(\A)\to L(\B)$ be an isomorphism of their intersection lattices, and assume that $\kappa(\A)<\kappa(\B)$.
Put $r=\mdr(\A)$.
Then $\kappa(\A)=r$, $\mdr(\B)\ge r+1$ and $d\ge2r+3$.
\begin{enumerate}
\item[\textup{(i)}] Let $H$ be a line which contains no intersection point of $\A$ and no intersection point of $\B$.
Then $L(\A\cup\{H\})\cong L(\B\cup\{H\})$.
If $d\ge2r+4$, then $\kappa(\A\cup\{H\})<\kappa(\B\cup\{H\})$; if $d=2r+3$, then $\kappa(\A\cup\{H\})=\kappa(\B\cup\{H\})=r+1$.
\item[\textup{(ii)}] Let $H\in\A$, let $H'=\varphi(H)$, and let $r_H$ be the number of intersection points of $\A$ on $H$.
Then $\varphi$ induces an isomorphism $L(\A\setminus\{H\})\cong L(\B\setminus\{H'\})$.
If $r_H\ge r+2$ or $d\ge2r+4$, then $\kappa(\A\setminus\{H\})<\kappa(\B\setminus\{H'\})$; if $r_H\le r+1$ and $d=2r+3$, then $\kappa(\A\setminus\{H\})=\kappa(\B\setminus\{H'\})=r$.
\end{enumerate}
\end{proposition}

The case $r_H\ge r+2$ of (ii) is the deletion lemma of Dimca and Pokora \cite[Lemma~3.4]{DP}, see also the last statement of \cite[Theorem~1.2]{DP}.
The new point in (ii) is the case $r_H\le r+1$, in which \cite[Lemma~3.4]{DP} gives only $\mdr(\B\setminus\{H'\})\ge r$.
If no line of $\A$ contains more than $r+1$ intersection points, the fact that corresponding sub-arrangements of $\A$ and $\B$ with at least $2r+3$ lines have different generic splitting types is implicit in \cite[Theorems~3.1(3) and~3.3]{AS2}.
Adding general lines to two arrangements with the same lattice and different minimal degrees, as in (i), is done in \cite[Example~4.16]{ADS} for Ziegler's arrangements.

\begin{proof}
Since $\kappa(\A)<\kappa(\B)\le\lfloor (d-1)/2\rfloor$, formula \eqref{eq:k} gives $\kappa(\A)=\mdr(\A)=r<\lfloor (d-1)/2\rfloor$, hence $d\ge2r+3$, and $\mdr(\B)\ge\kappa(\B)\ge r+1$.

Let $\mathcal C$ be an arrangement of $c$ lines which is not a pencil, let $H\in\mathcal C$ contain $r_H$ intersection points of $\mathcal C$, and let $\mathcal C'=\mathcal C\setminus\{H\}$.
We use the following facts.
\begin{enumerate}
\item[\textup{(a)}] $\mdr(\mathcal C')\le\mdr(\mathcal C)\le\mdr(\mathcal C')+1$.
\item[\textup{(b)}] If $c-1-r_H\ge\mdr(\mathcal C)$, then $\mdr(\mathcal C')=\mdr(\mathcal C)$.
\item[\textup{(c)}] If $r_H\ge\mdr(\mathcal C)+2$, then $\mdr(\mathcal C')=\mdr(\mathcal C)-1$.
\end{enumerate}
Here (a) is Lemma~\ref{lem:adddel}, (b) is \cite[Proposition~2.12(2)]{ADS} and (c) is \cite[Theorem~3.4]{ADS}; see also \cite[Proposition~2.9]{AS2}, where (b) follows from (i) and (ii), and (c) from (i) and (iii).
We apply them to $\A$ and to $\B$, which are not pencils: if one of them were a pencil, then so would be the other one, because their lattices are isomorphic, and both would have the generic splitting type $(0,d-1)$.

(i) The line $H$ meets the lines of $\A$, and those of $\B$, in $d$ different points, which are double points of the new arrangements; so the lattices are isomorphic, and by Lemma~\ref{lem:adddel} $\mdr(\A\cup\{H\})=r+1$ and $\mdr(\B\cup\{H\})=\mdr(\B)+1\ge r+2$.
The new arrangements have $d+1$ lines, and $\lfloor d/2\rfloor\ge r+1$.
Hence $\kappa(\A\cup\{H\})=r+1$ and $\kappa(\B\cup\{H\})=\min\{\mdr(\B)+1,\lfloor d/2\rfloor\}$, which is larger than $r+1$ if and only if $\lfloor d/2\rfloor\ge r+2$, that is, if and only if $d\ge2r+4$.

(ii) The isomorphism $\varphi$ maps the lines of $\A$ to the lines of $\B$ and preserves the sets of concurrent lines, so it induces an isomorphism $L(\A\setminus\{H\})\cong L(\B\setminus\{H'\})$, and $H'$ contains $r_H$ intersection points of $\B$.
The new arrangements have $d-1$ lines, and $\lfloor (d-2)/2\rfloor\ge r$, with $\lfloor (d-2)/2\rfloor\ge r+1$ if and only if $d\ge2r+4$.

Assume that $r_H\ge r+2$.
By (c), $\mdr(\A\setminus\{H\})=r-1$, so $\kappa(\A\setminus\{H\})=r-1$.
By (a), $\mdr(\B\setminus\{H'\})\ge r$, so $\kappa(\B\setminus\{H'\})\ge\min\{r,\lfloor (d-2)/2\rfloor\}=r$.

Assume that $r_H\le r+1$.
Then $d-1-r_H\ge d-r-2\ge r+1$, so (b) gives $\mdr(\A\setminus\{H\})=r$.
Moreover $\mdr(\B\setminus\{H'\})\ge r+1$: this follows from (a) if $\mdr(\B)\ge r+2$, and from (b), applied to $\B$ and $H'$, if $\mdr(\B)=r+1$.
Hence $\kappa(\A\setminus\{H\})=\min\{r,\lfloor (d-2)/2\rfloor\}=r$ and $\kappa(\B\setminus\{H'\})\ge\min\{r+1,\lfloor (d-2)/2\rfloor\}$.
If $d\ge2r+4$, the last number is $r+1$.
If $d=2r+3$, then $\lfloor (d-2)/2\rfloor=r$ and $\kappa(\B\setminus\{H'\})=r$.
\end{proof}

\begin{corollary}\label{cor:parity}
\begin{enumerate}
\item[\textup{(a)}] If $d$ is even and there are two arrangements of $d$ lines with isomorphic intersection lattices and different generic splitting types, then there are such arrangements with $d-1$ lines and with $d+1$ lines.
\item[\textup{(b)}] If the generic splitting type is determined by the lattice for all arrangements of $2m-1$ lines, then it is determined by the lattice for all arrangements of $2m-2$ lines and for all arrangements of $2m$ lines.
\item[\textup{(c)}] The smallest number of lines of two arrangements with isomorphic intersection lattices and different generic splitting types is $19$ or $21$.
\end{enumerate}
\end{corollary}

\begin{proof}
(a) In the notation of Proposition~\ref{prop:neighbours}, $d\ge2r+3$ and $d$ is even, so $d\ge2r+4$.
Apply (i) to a general line and (ii) to any line $H\in\A$.
(b) is the contrapositive of (a), applied to $d=2m-2$ and to $d=2m$.
(c) By \cite[Theorem~1.1]{AS3} this number is at least $19$, by Theorem~\ref{thm:21} it is at most $21$, and by (a) it is not $20$.
\end{proof}

\begin{remark}
That the smallest number of lines in (c) is odd also follows from \cite[Theorem~3.5]{AS2}.
Indeed, if the generic splitting type is determined by the lattice for arrangements of $2s+3$ lines, then the condition $(C_s)$ of \cite{AS2}, which is recalled below, holds, because $\kappa=\min\{\mdr,s+1\}$ for such arrangements; so if it is determined by the lattice for all arrangements of at most $2S+3$ lines, then by \cite[Theorem~3.5]{AS2} the same holds for $2S+4$ lines.
Corollary~\ref{cor:parity}(b) uses the hypothesis for $2m-1$ lines only, and it also gives the statement for $2m-2$ lines.

For the two arrangements of Theorem~\ref{thm:family} one has $d-2r-3=k-2$.
So Proposition~\ref{prop:neighbours}, applied $e$ times, gives again Proposition~\ref{prop:range}, and it shows again that the bound $e\le k-2$ cannot be improved; for the deletions this uses the count of the intersection points on the lines of $\A_0$ in Remark~\ref{rem:sharp}.
\end{remark}

\subsection*{Candidates and critical arrangements}
In \cite{AS2,AS3} the statement for $d\le18$ is obtained from the following condition $(C_s)$, for $s\le7$: if every line of a lattice of $2s+3$ lines contains at most $s+1$ intersection points and all realizations of the lattice have $\mdr\ge s$, then either all realizations have $\mdr=s$ or none has \cite[Theorem~3.5]{AS2}.
By Section~\ref{sec:21} the lattice of the arrangements $\A_\tau$ satisfies the hypothesis on the lines with $s=9$.
All its realizations have $\mdr\ge9$.
Indeed, the three points of multiplicity $8$ are joined, two by two, by three different lines of the lattice, so in a realization they are not on a line, and in suitable coordinates the realization is an arrangement $\A(U,V,W)$ with $|U|=|V|=|W|=6$.
Each of its lines $z=vy$ contains six points $q_{v,w}$, four of which are triple points; so it contains exactly two points of $Z$.
A line which contains $Z$ would therefore coincide with each of the six lines $z=vy$.
Hence $\alpha(Z)\ge2$, and $\mdr\ge\min\{13,\,7+2\}=9$ by \eqref{eq:mdr}.
Since $\mdr(\A_{-1})=9$ and $\mdr(\A_\tau)=11$ for $\tau\neq-1$, the condition $(C_9)$ does not hold.

The arrangements $\A_\tau$ are consistent with the results of \cite{AS2} which hold for any number of lines.
The reduction formula \cite[Theorem~3.3]{AS2} expresses $\kappa(\A)$ through properties $P(s)$, $s<\lfloor (d-1)/2\rfloor$, each of which consists of conditions on the lattice and of one condition on a minimal degree.
For the lattice of $\A_\tau$ the conditions on the lattice fail for $s<9$ and hold for $s=9$, and the remaining condition in $P(9)$ is $\mdr(\A_\tau)\le9$; so the formula gives $\kappa(\A_{-1})=9$ and $\kappa(\A_\tau)=10$ for $\tau\neq-1$.
By \cite[Theorem~3.1(3)]{AS2}, the minimal degree of $\A_{-1}$ is still $9$ after any one of its lines is deleted.
Finally, by \cite[Theorem~C]{AS2} and \cite[Corollary~1.6]{AS3}, two arrangements $\A$, $\B$ with the same lattice and $\kappa(\A)<\kappa(\B)$ satisfy $\kappa(\A)\ge8$; here $\kappa(\A_{-1})=9$.
The pair $\A_{-1}$, $\A_\tau$ also satisfies the restrictions which \cite[Theorem~1.2]{DP} imposes on two arrangements with the same lattice and different generic splitting types: the maximal multiplicity $m=8$ of a point and $r=\mdr(\A_{-1})=9$ satisfy $4\le m\le r<(d-2)/2$.
Every line of $\A_{-1}$ contains at most $r+1$ intersection points and $d=2r+3$; so, by Proposition~\ref{prop:neighbours}, neither the deletion of a line nor the addition of a general line gives two arrangements of $20$ or of $22$ lines with different generic splitting types.

\subsection*{The point of multiplicity eight}
The point $P_1$ has multiplicity $m=8$ in $\A_\tau$, and $Z(\A_\tau)$ is the set of the twelve double points which lie on no line of $\A_\tau$ through $P_1$.
By \eqref{eq:mdr}, these points are contained in a conic for $\tau=-1$, namely in the union of the two missing lines $x=\pm y$, and in no cubic for $\tau\neq-1$; here $\mdr(\A_{-1})=m+1$ and $d=2m+5$.
The analogous situation with a line in place of the conic would be an arrangement with $\mdr(\A)=m<\lfloor (d-1)/2\rfloor$ at a point of multiplicity $m$, and a second arrangement with the same lattice in which the corresponding points are not on a line.
We do not know whether this occurs; by \cite[Theorem~1.2]{DP} it can occur only if $m$ is the maximal multiplicity of a point and $d\le3m+1$.

\begin{question}
Is the generic splitting type of an arrangement of $19$ lines determined by its intersection lattice?
By Corollary~\ref{cor:parity}(b), a positive answer implies a positive answer for arrangements of $20$ lines.
\end{question}

\begin{question}
Let $d$ be one of the remaining values $22,\dots,28$, $32,\dots,36$, $44$, $52$.
Is there a pair of arrangements of $d$ lines with the same lattice and different generic splitting types?
By Corollary~\ref{cor:parity}(a), a pair with an even number $d$ of lines gives pairs with $d-1$ and with $d+1$ lines; so if there is no pair with $23$, $25$ or $27$ lines, then there is none with $22,\dots,28$ lines, and if there is no pair with $33$ or $35$ lines, then there is none with $32,\dots,36$ lines.
Is there such a pair of arrangements defined over the real numbers, or one which is not related to a ramified cover of the plane?
\end{question}

\medskip
\noindent\textbf{Use of generative AI.}
Claude (Anthropic) was used for literature search, programming, and drafting the text; ChatGPT (OpenAI) for auditing and editorial assistance.
After using these tools, the authors reviewed and edited the content and take full responsibility for the content of the publication.

\end{document}